\documentclass[11pt,a4paper]{article}
\usepackage[margin=28mm]{geometry}
\usepackage[T1]{fontenc}
\usepackage{lmodern}
\usepackage{amsmath,amssymb,amsthm}
\usepackage{microtype}
\usepackage{xcolor}
\usepackage[hidelinks]{hyperref}
\usepackage{xurl}
\usepackage{etoolbox}
\usepackage{lineno}

\apptocmd{\thebibliography}{\setlength{\itemsep}{1pt}}{}{}
\hypersetup{pdftitle={Edit distance and domination within Weisfeiler--Leman classes},
pdfauthor={Oleg Pikhurko and Oleg Verbitsky},
pdfkeywords={Weisfeiler--Leman refinement, graph edit distance, domination number}}
\newtheorem{theorem}{Theorem}
\newtheorem{lemma}[theorem]{Lemma}

\newtheorem{corollary}[theorem]{Corollary}
\newtheorem{claim}{Claim}[theorem]
\theoremstyle{remark}
\newtheorem{remark}[theorem]{Remark}

\newcommand{\refeq}[1]{(\ref{eq:#1})}
\newcommand{\function}[2]{:#1 \rightarrow #2}

\usepackage{comment}
\excludecomment{bonus}

\title{Edit distance and domination within Weisfeiler--Leman classes}
\author{Oleg Pikhurko\thanks{\raggedright Mathematics Institute and DIMAP,
University of Warwick, Coventry CV4 7AL, UK.
Email: \texttt{o.pikhurko@warwick.ac.uk}.}
\and Oleg Verbitsky\thanks{\raggedright Institut f\"ur Informatik,
Humboldt-Universit\"at zu Berlin, Unter den Linden 6,
D-10099 Berlin, Germany. On leave from IAPMM, Lviv, Ukraine.
Email: \texttt{oleg.verbitsky@hu-berlin.de}.}}
\date{}
\begin{document}

\maketitle
\begin{abstract}
We show that, for every positive integer-valued function $k(n)=o(\ln n)$, there are $n$-vertex graphs which are indistinguishable by
$k(n)$-dimensional Weisfeiler--Leman refinement and which disagree on at least $(1/2-o(1))\binom n2$ vertex pairs
under every relabelling. This is asymptotically the largest possible
separation. Furthermore, for every fixed normalised
distance threshold below the universal bound, logarithmic dimension
is necessary in the worst case, matching the dependence on the number of vertices in a
recent upper bound for robust graph isomorphism obtained by Dahan, Grohe, Neuen, and Novotn{\'y}~\cite{DahanGroheNeuenNovotny26}. 

We also construct, for each fixed dimension $k\ge2$ and every
sufficiently large $n$, $k$-WL-equivalent graphs of order $n$ with domination
numbers $k+1$ and at least $(1/k-o(1))\log_2 n$, respectively.
\end{abstract}

\section{Introduction}\label{sec:introduction}


The Weisfeiler--Leman refinements form a hierarchy of graph invariants
obtained by repeatedly refining colours of vertex tuples. We write $G\equiv_k H$ if the graphs are indistinguishable by
the $k$-dimensional Weisfeiler--Leman refinement, abbreviated to
$k$-WL. (We refer the reader to Section~\ref{sec:preliminaries} for all definitions and conventions, including ordinary colour refinement when
$k=1$.) Increasing
$k$ gives stronger tests for isomorphism.

A natural
quantitative question is how different two graphs can be when a given
refinement fails to distinguish them.  For every positive integer-valued function $k(n)=o(\ln n)$, we
construct $n$-vertex $k(n)$-WL-equivalent graphs $G$ and $H$
with edit distance $(1/2-o(1))\binom n2$ as $n\to\infty$.
This is best possible up to the error term. 

This construction can potentially 
be used to show that various other graph parameters can
differ significantly within a $k$-WL class. As an illustration, we present such results for the domination number, which is another problem that has been 
previously studied in this context.

\subsection{Edit distance}

For two graphs $G$ and $H$ on the same vertex set, let $\delta(G,H):=|E(G)\bigtriangleup E(H)|$
be the number of pairs on which their adjacency relations differ.
For graphs $G$ and $H$ of the same order, their \emph{edit distance} is defined by
\begin{equation}\label{eq:edit}
 \delta_{\mathrm{edit}}(G,H):=\min_{G'\cong G,\ V(G')=V(H)} \delta(G',H).
\end{equation}
Thus each edge insertion or deletion costs one, and relabelling is
free.

Any two $1$-WL-equivalent graphs of order $n$ have the same number
of edges. By averaging over all vertex bijections, we can upper bound their edit
distance by half of $\binom n2$, see Subsection~\ref{ss:upper-bound}.

Our first result shows that this bound is asymptotically attained as $n\to\infty$, provided the dimension $k(n)$ grows more slowly than the logarithm of $n$ (in particular, this applies to every constant function $k$).

\begin{theorem}\label{thm:sublog}
Let $k(n)$ be a positive integer-valued function with
$k(n)=o(\ln n)$. Then
\begin{equation}\label{eq:sublog-limit}
 \lim_{n\to\infty}
 \max_{\substack{|V(G)|=|V(H)|=n\\G\equiv_{k(n)} H}}
 \frac{\delta_{\mathrm{edit}}(G,H)}{\binom n2}=\frac12.
\end{equation}
\end{theorem}

The following strengthening of Theorem~\ref{thm:sublog} gives a positive quadratic separation at logarithmic
dimension, for every fixed normalised distance threshold below $1/4$.

\begin{theorem}\label{thm:logarithmic}
For every $0<\varepsilon<1/4$, there are constants
$C_\varepsilon>0$ and $n_0$ such that, for every $n\ge n_0$,
some graphs $G,H$ of order $n$ satisfy
\begin{equation}\label{eq:logarithmic}
 G\equiv_{\lfloor C_\varepsilon\ln n\rfloor}H
 \quad\text{and}\quad \delta_{\mathrm{edit}}(G,H)\ge\left(\frac14-\varepsilon\right) n^2.
\end{equation}
\end{theorem}

Dahan, Grohe, Neuen and Novotn\'y
\cite[Theorem~5.9]{DahanGroheNeuenNovotny26} proved that
$O(\varepsilon^{-1}\ln n)$-WL distinguishes every pair of
$n$-vertex graphs at edit distance at least $\varepsilon n^2$.
Theorem~\ref{thm:logarithmic} makes the dependence on $n$ sharp
for each fixed $0<\varepsilon<1/4$. It also gives a negative answer
to their question~\cite[p.~18]{DahanGroheNeuenNovotny26} whether a dimension depending only on
$\varepsilon$ suffices.
Their previous lower bound~\cite[Theorem~5.17]{DahanGroheNeuenNovotny26} gives, for every $k\ge1$ and $n\ge k$,
$k$-WL-equivalent graphs of order $\Theta(n)$ at edit distance at
least $n^2/k$.
Our results attain the universal asymptotic maximum for fixed $k$
and keep a positive quadratic separation when $k$ grows
logarithmically.

Robust graph isomorphism on sparse graphs and its semidefinite
relaxations were studied by O'Donnell, Wright, Wu and
Zhou~\cite{ODonnellWrightWuZhou14}. The discrepancy in that work is
normalised by the number of edges. Graphs with $O(n)$ edges have
edit distance $O(n)$, so the dense separation
considered here requires a different construction than the one in~\cite{ODonnellWrightWuZhou14}.

\subsection{Domination number}

A \emph{dominating set} in a graph $G$ is a set of vertices such
that every vertex belongs to the set or has at least one neighbour in it. The
\emph{domination number} $\gamma(G)$ is the minimum size of such a
set. Arvind, Fuhlbr\"uck, K\"obler and Verbitsky
\cite[Theorem~6.5, Part~2]{ArvindFuhlbruckKoblerVerbitsky22} proved that, for infinitely many orders, the
ratio of domination numbers of two $1$-WL-equivalent graphs can
have logarithmic order.
They
also asked whether or not this remains true in every fixed
dimension $k$. We answer this question in the affirmative.

\begin{theorem}\label{thm:domination}
Fix an integer $k\ge2$.
For every sufficiently large integer $n$, there are $k$-WL-equivalent
graphs $G_n$ and $H_n$ of order $n$ such that
\begin{gather}
 \gamma(G_n)=k+1,
 \label{eq:domination-small}\\
 \gamma(H_n)\ge\left(\frac1k-o(1)\right)\log_2 n.
 \label{eq:domination-large}
\end{gather}
\end{theorem}

The smaller domination number $k+1$ is best possible for any gap, since $k$-WL detects whether there is a dominating set of
size at most $j$ for each $j\le k$, see Lemma~\ref{lm:dom}.
Theorem~\ref{thm:domination} (together with the known fractional
domination argument presented in Subsection~\ref{ss:growth})  shows that the largest ratio of
domination numbers in one $k$-WL class is $\Theta_k(\ln n)$ for
every fixed $k\ge1$.

Theorem~\ref{thm:domination} has consequences for the computational complexity of the Dominating Set problem.
As is well known \cite{Johnson74,Lovasz75},
the classical greedy Set Cover algorithm finds a dominating set of size at most $(1+\ln n)\gamma(G)$. 
On the other hand, the domination number
cannot be approximated in polynomial time within a factor of $(1-\epsilon)\ln n$,
for any $\epsilon\in(0,1)$, unless $\mathrm{NP}=\mathrm{P}$;
see \cite[Theorem~6.5]{BonomoBresarGrippoMilanicSafe18} and the discussion in~\cite{KoutisWlodarczykZehavi23}. In terms of \emph{unconditional} results, Atserias and Dawar \cite{AtseriasDawar19} develop a framework for proving such
hardness results for restricted \emph{classes} of approximation algorithms.
They consider algorithms expressible in fixed-point logic with counting (FPC,
also denoted $\mathrm{IFP}+\mathrm C$).
This choice of a class of algorithms is well motivated by the work of
Anderson, Dawar and Holm~\cite[Theorem~4.3]{AndersonDawarHolm15} where it is shown
that linear optimisation for explicitly given rational linear programs
is expressible in FPC.
The subsequent paper of Dawar and Wang \cite[Theorem~6]{DawarWang17} extends this result to weak optimisation for explicitly bounded, full-dimensional semidefinite programs.
The relevance of the Weisfeiler--Leman algorithm is based on the fact
that every property expressible in FPC is $k$-WL-invariant for some $k$,
which directly follows from a closely related result of
Grädel and Otto \cite{GraedelOtto93} (cf.~\cite[Lemma 3.4.13]{Grohe17})
due to the tight connection between $k$-WL equivalence and $(k+1)$-variable first-order logic
with counting quantifiers; see Subsection~\ref{ss:logical} below.
Atserias and Dawar \cite{AtseriasDawar19} use this as a starting point for obtaining unconditional
hardness results for the vertex cover number and also show that this approach works
for other optimisation problems such as MAX 3SAT.
In this framework, our Theorem \ref{thm:domination} has the following consequence.

\begin{corollary}
  No algorithm expressible in FPC can approximate the domination number of an $n$-vertex graph
  within a factor of~$o(\ln n)$.
\end{corollary}

Atserias and Maneva \cite[Theorems~1 and~2]{AtseriasManeva13} established the interleaving of
the Sherali--Adams and counting-logic hierarchies.
Their preservation theorem for local linear programs applies to each fixed-level
Sherali--Adams relaxation of Minimum Dominating Set. Combined with
Theorem \ref{thm:domination}, it implies that
the integrality gap of the standard integer programming formulation of Minimum Dominating Set
remains $\Theta_k(\log n)$ at every fixed level $k$ of the Sherali--Adams hierarchy.
Note that the basic LP relaxation already achieves an $O(\log n)$ approximation; see
the discussion at the end of Section~\ref{sec:domination}.

\subsection{Comments on the construction}

Let us briefly and informally discuss the construction of $k$-WL-equivalent graphs used in this paper and its connections to some previous constructions.
The graphs have vertex set $X\times\mathbb F_2^D$, where $X$ is some set and $\mathbb F_2=\{0,1\}$ denotes the field with 2 elements. A family of vectors $\phi(x)\in\mathbb F_2^D$,
for $x\in X$, determines the adjacency relations based on the local evaluations
$u\mapsto u\cdot\phi(x)$. Between any two distinct fibres $\{x\}\times \mathbb F_2^D$ and $\{y\}\times \mathbb F_2^D$, we can make an independent choice for each of the two graphs whether to keep these adjacencies or reverse them. If every set of at most $k$ evaluation vectors is linearly independent, then regardless of our complementation choices, the $k$-WL refinement cannot distinguish the graphs. In the associated bijection game, after one pebble is lifted, at most $k$ occupied vertices constrain the next bijection, and linear independence allows us to satisfy these constraints by translating each fibre by an appropriate vector in $\mathbb F_2^D$. We refer the reader to Section~\ref{sec:construction} for details.

Our use of local binary constraints is closely related to the
construction of Cai, F\"urer and Immerman
\cite[Corollary~6.5]{CaiFurerImmerman92}, which gives
non-isomorphic coloured cubic graphs requiring a linear number of
counting variables to distinguish. In the assignment-only version
described by Grohe, Lichter, Neuen and Schweitzer
\cite[p.~21:5]{GroheLichterNeuenSchweitzer25}, a vertex represents
a parity assignment to the edges incident with a base vertex, and
adjacency compares the two coordinates facing the same base edge.
Translations of these assignments control the twists
\cite[Lemma~4]{GroheLichterNeuenSchweitzer25}. Here the local
assignments come from one low-dimensional binary evaluation code,
and we compare fibres over a complete set of base pairs. This gives
dense graphs while retaining the interpolation needed for WL
equivalence. The random block-complement argument controls their
distance after arbitrary relabellings.

Affine systems over finite abelian groups also underlie
counting-logic constructions of Atserias, Bulatov and
Dawar~\cite{AtseriasBulatovDawar09}. Related local-assignment
constructions occur in work on quantum and non-signalling graph
isomorphisms~\cite{AtseriasMancinskaRobersonSamalSeveriniVarvitsiotis19}
and in Roberson's theory of oddomorphisms~\cite{Roberson26}.
The adjacency conventions in these constructions vary, but the
translation of local solutions is a common ingredient. 
This aspect is also related to the parity-lift argument in
\cite[Lemma~3.2]{OpenAI26}.
\medskip

\noindent\textbf{Organisation of the paper.} Section~\ref{sec:preliminaries} contains some definitions and preliminaries. We give the general construction in
Section~\ref{sec:construction}. An auxiliary
estimate about random complementations is proved in Section~\ref{sec:distance}. The stated edit-distance theorems are derived in Section~\ref{sec:growing}.
Section~\ref{sec:domination}
treats domination.
Section~\ref{sec:conclusion} contains some concluding remarks and open problems.

\section{Notation and preliminaries}\label{sec:preliminaries}

For a non-negative integer $s$, let $[s]:=\{1,\ldots,s\}$, with
$[0]:=\emptyset$. All logarithms are natural unless
the base is indicated. Constants implicit in asymptotic notation
may depend on parameters previously declared to be fixed. We write
$\mathbf 1_X$ for the indicator of a set or event $X$.

All graphs are finite, simple and undirected. We write $V(G)$ and $E(G)$ for the vertex and
edge sets of a graph $G$, and put $v(G):=|V(G)|$ and $e(G):=|E(G)|$ for its \emph{order} and \emph{size} respectively. The \emph{open
neighbourhood} and \emph{closed neighbourhood} of a vertex $a$ are denoted by 
\[
N_G(a):=\{b\in V(G): \{a,b\}\in E(G)\}
\] 
and
$N_G[a]:=N_G(a)\cup\{a\}$, respectively.

We write $K_s$ for the complete graph of order~$s$.
The notation $G\sqcup H$ denotes disjoint union. In particular,
$G\sqcup rK_1$ is obtained by adjoining $r$ isolated vertices.

For a graph $G$ and an integer $s\ge1$, its \emph{clique blowup}
$G^{[s]}$ has vertex set $V(G)\times[s]$. Distinct vertices
$(a,i)$ and $(b,j)$ are adjacent if and only if $a=b$ or $\{a,b\}\in E(G)$.
Thus every original vertex is replaced by a clique of order $s$, and every original edge is replaced by a complete bipartite graph.
Equivalently, $G^{[s]}=G\cdot K_s$, where $\cdot$ denotes the lexicographic graph product.

The field with two elements is denoted by $\mathbb F_2$. All vector operations are over $\mathbb F_2$, unless stated otherwise. The \emph{dot} (or \emph{scalar})
product of  $v,u\in\mathbb F_2^D$ is $v\cdot u:=\sum_{i=1}^D v_iu_i\in \mathbb F_2$. For a
vector subspace $U\le\mathbb F_2^D$, its \emph{orthogonal complement} is
\[
U^\perp:=\{v\in\mathbb F_2^D:u\cdot v=0\text{ for every }u\in U\}.
\]

For a
binary matrix $M$, its \emph{weight} $\operatorname{wt}(M)$ is the
number of its non-zero entries. If $M$ is symmetric (e.g.\ an adjacency matrix) then both entries corresponding
to an unordered pair of distinct indices are counted. We write $I_s$ and $J_s$ for
the identity and all-one matrices of order $s$.  The adjacency
matrix of $G$ is denoted by $A_G$. 

\subsection{Weisfeiler--Leman equivalence}

We recall the convention for $k$-dimensional Weisfeiler--Leman
refinement used here. For $k\ge2$, the initial colour
$\chi_0(\bar a)$ of a tuple $\bar a\in V(G)^k$ records all
equalities and adjacencies between its coordinates. If the graph
has vertex colours, these are recorded as well. Subsequent
colours are defined by the joint refinement
\begin{equation*}
 \chi_{r+1}(\bar a):=
 \left(\chi_r(\bar a),
 \{\!\{(\chi_r(\bar a[b/1]),\ldots,
          \chi_r(\bar a[b/k])):b\in V(G)\}\!\}\right),
\end{equation*}
where $\bar a[b/i]$ is obtained by replacing coordinate $i$ by
$b$, and double braces denote a multiset. Colours are regarded
as the formal objects defined by this recursion, so that colours
in different graphs can be compared. We write $G\equiv_k H$ if
each colour has the same multiplicity in the two graphs at every
round, equivalently after the colour partitions in both graphs have stabilised.
For $k=1$, we use ordinary colour refinement: the new colour of
a vertex records its old colour and the multiset of the colours
of its neighbours. These are the conventions in~\cite[Section 5.1]{DahanGroheNeuenNovotny26}.

Note that $G\equiv_k H$ implies $G\equiv_j H$ for
$1\le j\le k$. This follows, for example, from the inclusion of the
corresponding counting logics in Subsection~\ref{ss:logical}.

\subsection{Bijection game}

Whether or not the $k$-dimensional Weisfeiler--Leman algorithm distinguishes graphs $G$ and $H$
can be characterised in terms of the following
\emph{$\ell$-pebble bijection game}. There are two players, called \emph{Spoiler} and \emph{Duplicator}, to whom we will refer respectively as him and her.
Spoiler has pebbles $p_1,\ldots,p_\ell$, each given in duplicate.
The pebble pairs $p_1,\ldots,p_\ell$ are all
initially off the board. Write $a_i$ and $b_i$ for the vertices occupied by the
$i$th pair in $G$ and $H$, respectively, when this pair is on the board.
Each round has three moves:
\begin{itemize}
\item
Spoiler chooses $i\le\ell$ and lifts that pair of pebbles if it is on the board;
\item
Duplicator responds with a bijection $\alpha\function{V(G)}{V(H)}$ having the property that
$\alpha(a_j)=b_j$ for every $j\in [\ell]\setminus\{i\}$ such that $p_j$ is on the board;
\item Spoiler chooses a vertex $a$ in $G$ and puts $p_i$ on $a$ and
  its copy on $\alpha(a)$ in $H$ (so the new values are $a_i:=a$ and $b_i:=\alpha(a)$).
\end{itemize}
Duplicator's objective is to keep the map $a_j\mapsto b_j$ a partial isomorphism between $G$ and $H$
in each round.
By Hella's game characterisation of counting logic~\cite{Hella92} and the WL characterisation of Cai, F\"urer and Immerman~\cite[Theorem~5.2]{CaiFurerImmerman92} (see the next subsection),
$G$ and $H$ are $k$-WL-equivalent
if and only if, in the $(k+1)$-pebble game, Duplicator can maintain a partial isomorphism for arbitrarily many rounds.
Thus, proving the $k$-WL equivalence of two graphs reduces to designing a successful strategy for Duplicator.

\subsection{Logical characterisation}\label{ss:logical}

Cai, F\"urer and Immerman \cite{CaiFurerImmerman92} characterised $k$-WL equivalence in purely logical terms.
$G\equiv_k H$ if and only if $G$ and $H$ satisfy the same
sentences in the first-order $(k+1)$-variable logic with counting quantifiers $\exists^{\ge t}$,
where an expression $\exists^{\ge t}x\,\Phi(x)$ for any non-negative integer $t$ means that there are at least $t$
vertices $x$ with property $\Phi(x)$.

\subsection{Some auxiliary results}

Here we collect some results that we will need later. The first lemma easily follows from the definitions and, for example, the game reformulation of the $k$-WL equivalence.

\begin{lemma}\label{lem:isolates}
Let $G$ and $H$ be graphs of the same order, and let $r\ge0$, $s\ge1$
and $k\ge1$ be integers. Then
\begin{equation}\label{eq:isolates}
 \delta_{\mathrm{edit}}(G\sqcup rK_1,H\sqcup rK_1)
 =\delta_{\mathrm{edit}}(G,H).
\end{equation}
If $G\equiv_k H$, then
\begin{equation}\label{eq:wl-blowups}
 G^{[s]}\equiv_k H^{[s]}
 \quad\text{and}\quad G\sqcup rK_1\equiv_k H\sqcup rK_1.
\end{equation}
\end{lemma}

Note that uniform blowups need not preserve the normalised edit distance, see
\cite[Example 13]{Pikhurko10} or  the example of Matsliah
in~\cite[Appendix B]{GoldreichKrivelevichNewmanRozenberg12}.

We will also need the following lemma, which in particular shows that the smaller domination number in
\refeq{domination-small} is at least $k+1$ and thus Theorem~\ref{thm:domination}
is best possible.

\begin{lemma}\label{lm:dom}
If $G\equiv_k H$ and $\gamma(G)\le k$, then
$\gamma(H)=\gamma(G)$.\end{lemma}
\begin{proof}
For $1\le j\le k$ and non-empty graphs,
the property $\gamma(G)\le j$ is expressible by the first-order sentence
\[
  \exists x_1\ldots\exists x_j\,\forall y\,
    \bigvee_{i=1}^j (y=x_i\ \vee\ y\sim x_i)
\]
with $j+1\le k+1$ variables, where $\sim$ stands for the adjacency relation. 
The lemma readily follows from the logical characterisation of $k$-WL equivalence in Subsection~\ref{ss:logical}.
\end{proof}

\subsection{The universal upper bound}\label{ss:upper-bound}

Any two $1$-WL-equivalent graphs of order $n\ge2$ have edit
distance at most $\frac12\binom n2$. Indeed, colour refinement
determines the degree sequence, so the two graphs have the same
number $e$ of edges. Put $M:=\binom n2$. Under a uniformly
random vertex bijection, the expected number of disagreements is
\begin{equation}\label{eq:average}
 e\left(1-\frac eM\right)+(M-e)\frac eM
 =2e\left(1-\frac eM\right)\le\frac M2,
\end{equation}
 and some bijection has at most this many disagreements.

Since $M/2<n^2/4$, the range $0<\varepsilon<1/4$ in
Theorem~\ref{thm:logarithmic} is the full non-trivial range for
WL-equivalent graphs.

\section{The construction}\label{sec:construction}

Let $X$ be a set of size $q\ge2$. Let $D\ge 1$ and $k\ge2$ be integers. Let $\phi:X\to\mathbb F_2^D$ be a map such that
\begin{equation}\label{eq:independence}
 \sum_{x\in S}\phi(x)\ne0,
 \quad\text{whenever }
 \emptyset\ne S\subseteq X\text{ and }|S|\le k.
\end{equation}
Equivalently, the vectors indexed by any set of at most $k$ distinct
elements of $X$ are linearly independent over $\mathbb F_2$. In particular,
every $\phi(x)$ is non-zero, and the columns are distinct if
$k\ge2$.
The vectors $\phi(x)$, $x\in X$, will be referred to as \emph{evaluation vectors}
or simply as \emph{columns}.

For a symmetric function $f:X\times X\to\mathbb F_2$ with
$f(x,x)=0$ for every $x\in X$, define a graph $G_f$ on the vertex set
\begin{equation*}
 V:=X\times\mathbb F_2^D
\end{equation*}
by joining distinct vertices $(x,u)$ and $(y,v)$ precisely when
\begin{equation}\label{eq:adjacency}
 u\cdot\phi(y)+v\cdot\phi(x)+f(x,y)=0.
\end{equation}
  For $x\in X$, we call the set $V_x:=\{x\}\times\mathbb F_2^D$ the
 \emph{fibre} of $x$.

Note that all sums in~\eqref{eq:independence} and~\eqref{eq:adjacency}
are over $\mathbb F_2$. Symmetry of $f$ makes the graph
undirected. The graph $G_f$ has order $q2^D$.
Each vertex $(x,u)$ has $2^{D-1}$ neighbours in every other fibre,
because $v\mapsto v\cdot\phi(x)$ is a non-zero linear
functional. The same count in its own fibre includes the
vertex itself since $f(x,x)=0$. Consequently,
\begin{equation}\label{eq:regular}
 G_f\text{ is }(q2^{D-1}-1)\text{-regular.}
\end{equation}

\begin{lemma}\label{lem:wl}
Suppose that~\eqref{eq:independence} holds for an integer
$k\ge2$. Then $G_f\equiv_k G_g$ for every two symmetric functions
$f,g:X\times X\to\mathbb F_2$ with zero diagonal. This remains
true if every fibre is given its own vertex colour.
\end{lemma}

\begin{proof} By the transitivity of $\equiv_k$, it suffices to prove the lemma when $g=0$, the constant-0 function.
We give Duplicator's strategy in the $(k+1)$-pebble bijection game
on $G_f$ and $G_0$. Call tuples
$\bar a=((x_i,u_i))_{i=1}^{\ell}$ in $G_f$ and
$\bar b=((x_i,v_i))_{i=1}^{\ell}$ in $G_0$
\emph{compatible} if there are vectors
$w_x\in\mathbb F_2^D$, one for each fibre $V_x$ occupied by the
tuples, such that
\begin{equation}\label{eq:compatible}
 \begin{split}
 v_i=u_i+w_{x_i},\quad&\text{for $i\in[\ell]$},\\
 w_x\cdot\phi(y)+w_y\cdot\phi(x)=f(x,y),
       \quad&\text{if $V_x$ and $V_y$ are both occupied}.
 \end{split}
\end{equation}
The last equation holds automatically for $x=y$, since $f(x,x)=0$. Compatible tuples have
the same equalities and adjacencies between their coordinates. Indeed,
the translation of $\mathbb F_2^D$ by $w_x$ is bijective on each fibre $V_x$, and the second equation
in~\eqref{eq:compatible} makes the adjacency equation
in~\eqref{eq:adjacency} for $G_0$ transform into the one for $G_f$ under these translations:
\[
(u+w_x)\cdot\phi(y)+(v+w_y)\cdot\phi(x)=u\cdot\phi(y)+v\cdot\phi(x)+f(x,y).
\]

Let us prove the extension property. Suppose that compatible
tuples occupy a set $S\subseteq X$ with $|S|\le k$. Retain
their vectors $w_y$, $y\in S$. For each $x\in X\setminus S$, choose
$w_x\in\mathbb F_2^D$ satisfying
\begin{equation}\label{eq:extension}
 w_x\cdot\phi(y)=f(x,y)+w_y\cdot\phi(x),
 \quad \text{for all $y\in S$}.
\end{equation}
The functionals $v\mapsto v\cdot\phi(y)$ for $y\in S$ are linearly independent
by~\eqref{eq:independence}, so the linear system in~\eqref{eq:extension} has at least one solution $w_x$ for
every right-hand side. Choose a solution separately for each
unoccupied fibre. Then
\begin{equation*}
 \alpha(x,u):=(x,u+w_x),\quad\text{for }(x,u)\in V,
\end{equation*}
is a bijection between the whole vertex sets. It matches the
specified tuples, and adjoining any vertex $a\in V$ to the first
tuple and $\alpha(a)$ to the second gives compatible tuples.
Indeed, at most one new fibre is occupied, and
\eqref{eq:extension} supplies all the new equations in
\eqref{eq:compatible}.

After a pebble is lifted, at most $k$ pebbles remain and their tuples
are still compatible. Starting from the empty position, Duplicator can
therefore compute and use $\alpha$ in each round, keeping the tuples compatible. As compatibility preserves adjacency,
equality and fibre colours, she wins.
\end{proof}

\begin{remark}\label{rem:codes}
The vectors  $\phi(x)$ for $x\in X$ define a binary linear code
\begin{equation*}
 C:=\{(u\cdot\phi(x))_{x\in X}:u\in\mathbb F_2^D\}
       \subseteq\mathbb F_2^X.
\end{equation*}
Condition~\eqref{eq:independence} implies that the projection of $C$ onto
any set of at most $k$ coordinates is surjective. The proof of Lemma~\ref{lem:wl} uses precisely
this property.
\end{remark}

\section{Random block complements}\label{sec:distance}

The next lemma, which gives a distance bound under arbitrary vertex relabelling, is independent of the code construction. However, it will be applied to graphs $G_f$ from the previous section and we re-use some symbols to indicate that their meanings parallel each other.
\begin{lemma}\label{lem:blocks}
Let $G$ and $H$ be graphs of order $n\ge2$, and let $q\ge2$ divide $n$.
Partition $V(G)$ into parts $X_1,\ldots,X_q$ of size $n/q$.
For each $i<j$, independently choose a uniform bit $f(i,j)$.
Form $G_f$ from $G$ by complementing the adjacencies between
$X_i$ and $X_j$ for each pair with $f(i,j)=1$. Put
\begin{equation}\label{eq:beta}
 \tau:=\sqrt{q(q-1)\bigl(q\ln(n^2/q)+\ln2\bigr)},
 \quad \beta:=\frac1{2q}+\frac{\tau}{q^2}.
\end{equation}
Then, with probability at least $1/2$,
\begin{equation}\label{eq:block-distance}
 \delta_{\mathrm{edit}}(G_f,H)
 \ge\left(\frac12-\beta\right)\frac{n^2}{2}.
\end{equation}
\end{lemma}

\begin{proof}
Let $T:=(a_1,\ldots,a_q)$ be a \emph{transversal} (that is, $a_i\in X_i$ for each $i\in [q]$), and
let $b:=(b_1,\ldots,b_q)$ be a tuple of distinct vertices of $H$.
Write $Z_f(T,b)$ for the number of pairs $i<j$ for which the adjacency
of $a_i$ and $a_j$ in $G_f$ differs from that of $b_i$ and $b_j$ in $H$.
There are at most
\begin{equation}\label{eq:pattern-count}
 (n/q)^q n^q=(n^2/q)^q
\end{equation}
choices of $(T,b)$. For each fixed choice, $Z_f(T,b)$ has the
binomial distribution with parameters $m:=\binom q2$ and $1/2$,
since each pair uses a different bit $f(i,j)$. Thus, for $t\ge0$,
\begin{equation}\label{eq:tail}
 \mathbb P\bigl(2Z_f(T,b)<m-t\bigr)
 \le \exp\left(-\frac{t^2}{2m}\right).
\end{equation}
Indeed, $m-2Z_f(T,b)$ is a sum of $m$ independent uniform signs.
Its moment generating function at $\lambda\ge0$ is
$(\cosh\lambda)^m$, which is at most $\exp(m\lambda^2/2)$ by comparison of power
series. Now, Markov's inequality with $\lambda:=t/m$ gives~\eqref{eq:tail}.

By~\eqref{eq:beta} and $2m=q(q-1)$, the upper bound
in~\eqref{eq:tail} at $t=\tau$ is $\frac12(q/n^2)^q$. A union bound
over the choices in~\eqref{eq:pattern-count} now shows that, with
probability at least $1/2$, every $(T,b)$ satisfies
\begin{equation}\label{eq:all-patterns}
 2Z_f(T,b)\ge m-\tau=\left(\frac12-\beta\right)q^2.
\end{equation}

Fix such an $f$ and any bijection $\pi:V(G_f)\to V(H)$. Choose
each $a_i$ independently and uniformly in $X_i$, and let
$\pi(T):=(\pi(a_1),\ldots,\pi(a_q))$. Every unordered vertex pair
in distinct parts is selected with probability $(q/n)^2$. Thus, if
$d(\pi)$ is the total number of disagreements under $\pi$, then
\[
 \left(\frac qn\right)^2 d(\pi)
 \ge \mathbb E_T Z_f(T,\pi(T))
 \ge \frac12\left(\frac12-\beta\right)q^2
\]
by~\eqref{eq:all-patterns}. Minimising over $\pi$
gives~\eqref{eq:block-distance}.
\end{proof}

In the construction~\eqref{eq:adjacency}, changing $f(x,y)$
complements precisely the block between the fibres $V_x$ and
$V_y$. Applying Lemma~\ref{lem:blocks} with $G=H=G_0$ and
$n=q2^D$ gives the error
\begin{equation}\label{eq:code-error}
 \beta(q,D):=\frac1{2q}
 +\sqrt{\left(1-\frac1q\right)
 \left(\frac{\ln q+2D\ln2}{q}+\frac{\ln2}{q^2}\right)}.
\end{equation}
In particular, $D=o(q)$ implies $\beta(q,D)=o(1)$ as
$q\to\infty$.

\section{Random codes}\label{sec:growing}

The following simple probabilistic construction of evaluation vectors will suffice for deriving the stated results on the edit distance.
Let
\begin{equation*}
 H_2(x):=-x\log_2x-(1-x)\log_2(1-x),\quad\text{for $0<x<1$},
\end{equation*}
denote the \emph{binary entropy function}.

\begin{lemma}\label{lem:random-code}
Let $q,D,k$ be positive integers with $k\le q$. If
\begin{equation}\label{eq:code-count}
 2^{-D}\sum_{j=1}^k\binom qj<1,
\end{equation}
then there are vectors $\phi(1),\ldots,\phi(q)\in\mathbb F_2^D$
satisfying~\eqref{eq:independence}. In particular, if
$0<\delta<1/2$ and $H_2(\delta)<\alpha$, then for all
sufficiently large $q$ we may take
\begin{equation}\label{eq:random-parameters}
 D:=\lceil\alpha q\rceil\quad\text{and}\quad k:=\lfloor\delta q\rfloor.
\end{equation}
\end{lemma}

\begin{proof}
Choose the $q$ vectors independently and uniformly. For any
fixed non-empty set of indices their sum is uniform in
$\mathbb F_2^D$, so it is zero with probability $2^{-D}$. A
union bound proves the first assertion. For the second assertion, use
\begin{equation}\label{eq:entropy}
 \sum_{j=0}^{\lfloor\delta q\rfloor}\binom qj
 \le2^{qH_2(\delta)}.
\end{equation}
Indeed, in the binomial expansion of
$(\delta+(1-\delta))^q=1$, each factor
$\delta^j(1-\delta)^{q-j}$ with $j\le\delta q$ is at
least $\delta^{\delta q}(1-\delta)^{(1-\delta)q}$, proving~\eqref{eq:entropy}. Thus the left-hand side of
\eqref{eq:code-count} is at most
$2^{qH_2(\delta)-D}=o(1)$.
\end{proof}

We first prove Theorem~\ref{thm:logarithmic} and then deduce
Theorem~\ref{thm:sublog}.

\begin{proof}[Proof of Theorem~\ref{thm:logarithmic}]
Fix $0<\varepsilon<1/4$ and put
$\rho:=2/\varepsilon^2$ and $C_\varepsilon:=1/(4\ln(4\rho))$.
For a sufficiently large integer $n$, let $2^D$ be the largest power
of two at most $n/(\rho\ln n)$. Set $q:=\lfloor n/2^D\rfloor$ and
$N:=q2^D$. Since $n/(2\rho\ln n)<2^D\le n/(\rho\ln n)$, we have
\begin{equation}\label{eq:direct-order}
 \rho\ln n-1<q<2\rho\ln n\quad\text{and}\quad 0\le n-N<2^D.
\end{equation}
In particular, $N/n\to1$ as $n\to\infty$.

Set $k:=\lfloor C_\varepsilon\ln n\rfloor$, so that $2\le k\le q$
for all sufficiently large $n$. Multiplying each term of the sum
below by $(4\rho)^{k-j}\ge1$ and applying the binomial theorem gives
\[
 \sum_{j=0}^k\binom qj
 \le (4\rho)^k\left(1+\frac1{4\rho}\right)^q
 \le n^{1/4}\exp\left(\frac{q}{4\rho}\right)
 \le n^{3/4}<2^D.
\]
The last two inequalities use~\eqref{eq:direct-order} and
$2^D>n/(2\rho\ln n)$, respectively. Thus Lemma~\ref{lem:random-code}
gives $q$ columns satisfying~\eqref{eq:independence}.

For these parameters, $\ln q+2D\ln2=\ln(N^2/q)\le2\ln n$.
By~\eqref{eq:code-error} and the lower bound on $q$
in~\eqref{eq:direct-order},
\begin{equation}\label{eq:direct-beta}
 \beta(q,D)\le\frac1{2q}
 +\sqrt{\frac{2\ln n}{q}+\frac{\ln2}{q^2}}
 \le\sqrt{\frac2\rho}+o(1)=\varepsilon+o(1).
\end{equation}
Apply Lemma~\ref{lem:blocks} to the pair $(G_0,G_0)$ and take
a choice of $f$ satisfying~\eqref{eq:block-distance}. Then
$G_f\equiv_k G_0$ by Lemma~\ref{lem:wl}. Adjoin $n-N$ isolated
vertices to each graph to obtain $G$ and $H$ of order $n$.
By Lemma~\ref{lem:isolates}, $G\equiv_k H$ and
\[
 \frac{\delta_{\mathrm{edit}}(G,H)}{n^2}
 =\frac{\delta_{\mathrm{edit}}(G_f,G_0)}{n^2}
 \ge\left(\frac14-\frac{\beta(q,D)}2\right)
       \left(\frac Nn\right)^2
 \ge\frac14-\frac{\varepsilon}{2}-o(1).
\]
The last inequality uses~\eqref{eq:direct-beta} and $N/n\to1$.
Its right-hand side exceeds $1/4-\varepsilon$ for all sufficiently
large $n$, proving~\eqref{eq:logarithmic}.
\end{proof}

\begin{proof}[Proof of Theorem~\ref{thm:sublog}]
Fix $0<\varepsilon<1/4$. Since $k(n)=o(\ln n)$, we have
$k(n)\le\lfloor C_\varepsilon\ln n\rfloor$ for all sufficiently
large $n$. The graphs in Theorem~\ref{thm:logarithmic} are then
$k(n)$-WL-equivalent by monotonicity. Thus the maximum
in~\eqref{eq:sublog-limit} for such $n$ is at least
$(1/4-\varepsilon)n^2/\binom n2>
1/2-2\varepsilon$.
By letting $\varepsilon$ tend to $0$ from above, we obtain
a lower bound of $1/2$ for the limit inferior in~\eqref{eq:sublog-limit}. Equation~\eqref{eq:average}
bounds the limit superior by $1/2$.
\end{proof}

\section{A logarithmic gap for the domination number}
\label{sec:domination}

We now prove Theorem~\ref{thm:domination}, using evaluation vectors
that retain many columns in all subspaces of small codimension. This property will allow us to rule out
small dominating sets after taking random block complementations.

\begin{lemma}\label{lem:domination-columns}
Fix an integer $k\ge2$.
For every sufficiently large integer $m$, put
\begin{equation}\label{eq:domination-parameters}
 q:=2^m,\quad c:=k+4,\quad
 D:=(k-1)m+\lceil c\log_2m\rceil\quad\text{and}\quad
 r:=\lfloor m-c\log_2m\rfloor.
\end{equation}
Then there is an injective map $\phi:[q]\to\mathbb F_2^D$ with the following properties:
\begin{enumerate}
\item\label{it:LinInd} every set of at most $k$ distinct columns is linearly independent;
\item\label{it:domination-circuit} the columns $\phi(1),\ldots,\phi(k+1)$ (which we call \emph{planted}) satisfy
\begin{equation}\label{eq:domination-circuit}
 \phi(1)+\cdots+\phi(k+1)=0;
\end{equation}
\item\label{it:UPerp} for every subspace $U\le\mathbb F_2^D$ of dimension at most $r$,
\begin{equation}\label{eq:domination-richness}
 \bigl|\{x\in[q]:\phi(x)\in U^\perp\}\bigr|
 \ge q2^{-\dim U-3}.
\end{equation}
\end{enumerate}
\end{lemma}

\begin{proof}
	Define $\phi(j):=e_j$ for $j\in[k]$, where $e_j$ is the $j$-th
	standard basis vector of $\mathbb F_2^D$, and put
	$\phi(k+1):=e_1+\cdots+e_k$. These planted columns satisfy
	\eqref{eq:domination-circuit} (i.e.\ Property~\ref{it:domination-circuit} of the lemma). Also, note that no proper non-empty subset of them
	has sum zero. 
	
We add further $q-k-1$ vectors by using the following randomised greedy construction.
 For $k+1\le i\le q$, let $F_i$
	consist of all sums of at most $k-1$ distinct columns among
	$\phi(1),\ldots,\phi(i)$, including the empty sum. We have
	\begin{equation}\label{eq:domination-forbidden}
		|F_i|\le(i+1)^{k-1}\le q^{k-1}\le 2^D/m^c,\quad \text{for $k+1\le i<q$}.
	\end{equation}
	For each $i=k+1,\ldots,q-1$, choose $\phi(i+1)$ uniformly from the non-empty set
	$\mathbb F_2^D\setminus F_i$. 
	
This ensures that Property~\ref{it:LinInd} holds deterministically.	
Indeed, suppose that $\sum_{i\in S}\phi(i)=0$ for some non-empty
$S\subseteq[q]$ with $|S|\le k$, and put $j:=\max S$.
Since the planted columns form a circuit of size $k+1$, we have $j\ge k+2$.
Thus $\phi(j)=\sum_{i\in S\setminus\{j\}}\phi(i)$ is a sum of at most
$k-1$ earlier columns, so $\phi(j)\in F_{j-1}$, contrary to the choice
of $\phi(j)$.

	To establish the third property, we would like to use the fact that the forbidden set $F_i$ occupies, say, at most half of each tested subspace $U^\perp$
	(and thus each new random vector is reasonably likely to land in $U^\perp$).
	The upper bound~\eqref{eq:domination-forbidden} on $|F_i|$ alone does not suffice for this. We shall use a property of the chosen columns that holds with probability $1-o(1)$ and controls
	$|U^\perp\setminus F_q|$ by Claim~\ref{cl:cosets} below.
	
We now define this property $\mathcal G$. It states that, after all $q$ columns have been chosen, every
	affine subspace of codimension $d\le r$ contains at most $4q2^{-d}$
	of the chosen $q$ columns.
	\begin{claim}\label{cl:cosets}	If  $\mathcal G$ holds then, for every subspace
		$U\le\mathbb F_2^D$ of dimension $d\le r$, we have 
		\begin{equation}\label{eq:domination-available}
			|U^\perp\setminus F_q|\ge(1-5m^{-c})2^{D-d}\ge \frac12\,\big|U^\perp\big|.
		\end{equation}
	\end{claim}	
	
	\begin{proof}[Proof of Claim] Put $p:=2^{-d}$. 
		Fix a non-zero $w\in F_q\cap U^\perp$ and choose $S\subseteq[q]$
		with $1\le |S|\le k-1$ such that $w=\sum_{i\in S}\phi(i)$.
		Put $j:=\max S$ and $z:=\sum_{i\in S\setminus\{j\}}\phi(i)$. Clearly, there are at most $q^{k-2}$
		possibilities for the sum and thus for $z$. Once $z$ is fixed, the last column $\phi(j)=w+z$ must lie in the translate $U^\perp+z$.
		This affine subspace has codimension $d$, so it contains at
		most $4qp$ chosen columns by $\mathcal G$.
		Accounting also for the empty sum in $F_q\cap U^\perp$, we obtain
		\begin{equation}\label{eq:domination-local-forbidden}
			|F_q\cap U^\perp|\le 1+q^{k-2}\cdot 4p q
			\le 5p q^{k-1}\le 5m^{-c}2^{D-d}.
		\end{equation}
		Since $|U^\perp|=2^{D-d}$, this
		proves~\eqref{eq:domination-available} for large $m$.\end{proof}
	
	Let us show that $\mathcal G$ holds with probability $1-o(1)$. Note that,
	by~\eqref{eq:domination-parameters},
	\begin{equation}\label{eq:domination-scales}
		q2^{-r}=2^{\lceil c\log_2m\rceil}\ge m^c
		\quad\text{and}\quad (D+1)r=O_k(m^2).
	\end{equation}
	Fix an affine subspace $A$ of codimension $d\le r$ and put
	$p:=2^{-d}$. For $k+1\le i<q$, define
	\[
	h_i(A):=\frac{|A\setminus F_i|}{2^D-|F_i|},
	\]
	which is the conditional probability of hitting $A$ at step~$i+1$ given the first $i$ columns.
	By~\eqref{eq:domination-forbidden}, $h_i(A)\le p/(1-m^{-c})\le3p/2$.
	Let $I_{i+1}$ indicate that $\phi(i+1)\in A$, and let $Z_A$ be the sum
	of these indicators over the $b:=q-k-1$ random choices. Note that
	\[
	\mathbb E(2^{I_{i+1}}\mid \mathcal F_i)=1+h_i(A)\le1+3p/2,
	\]
	where $\mathcal F_i$ is the $\sigma$-algebra generated by $\phi(k+2),\dots,\phi(i)$. Hence
	iterated conditional expectation gives $\mathbb E\,2^{Z_A}\le(1+3p/2)^b$.
	The planted columns contribute at most $k+1\le qp$,
	by~\eqref{eq:domination-scales}. Thus the probability that $A$
	exceeds its threshold is at most
	\begin{equation}\label{eq:domination-coset-tail}
		\mathbb P(Z_A>3qp)\le 2^{-3qp}(1+3p/2)^b
		\le \exp\bigl(-(3\ln 2-3/2)qp\bigr).
	\end{equation}
	Every affine subspace of codimension at most $r$ can be specified by
	$r$ affine equations. Thus there are at
	most $2^{(D+1)r}$ choices of $A$. Since $qp\ge q2^{-r}\ge m^c$ and $c>2$,
	summing~\eqref{eq:domination-coset-tail} over all $A$ gives
	$\mathbb P(\mathcal G^c)=o(1)$ by~\eqref{eq:domination-scales}.

	Now fix a subspace $U\le \mathbb F_2^D$ of dimension $d\le r$. Take $A:=U^\perp$
	and $p:=2^{-d}$.
	On $\mathcal G$, the inclusion $F_i\subseteq F_q$ and Claim~\ref{cl:cosets}
	give $h_i(A)\ge 2^{-D}|U^\perp\setminus F_q|\ge p/2$ at every
	step. 	
Thus we can construct $(b,p/2)$-binomially distributed random variable~$B$ such that, deterministically, 
 $Z_A\ge B$ on $\mathcal G$ (that is,  $Z_A\, \mathbf1_{\mathcal G}\ge B\,\mathbf1_{\mathcal G}$). The Chernoff bound gives
	\begin{equation}\label{eq:domination-richness-tail}
		\begin{aligned}
			\mathbb P\bigl(\mathcal G\cap\{Z_A<qp/8\}\bigr)
			&\le \mathbb P(B<qp/8)\le 2^{qp/8}\,\mathbb E\,2^{-B}\\
			&=2^{qp/8}(1-p/4)^b
			\le \exp\bigl(-(1-\ln 2)qp/8\bigr),
		\end{aligned}
	\end{equation}
	since $b\ge q/2$ for large $m$. There are at most $2^{(D+1)r}$
	choices for $U^\perp$, so the sum of~\eqref{eq:domination-richness-tail}
	is $o(1)$ by~\eqref{eq:domination-scales}.
	As $\mathbb P(\mathcal G)=1-o(1)$, there is a run that passes the
	test and has at least $q2^{-\dim U-3}$ new columns in each such
	$U^\perp$. This proves Part~\ref{it:UPerp} and finishes the proof of the lemma.
\end{proof}

\begin{proof}[Proof of Theorem~\ref{thm:domination}]
	Fix $k\ge2$. For each sufficiently large $m$, take the columns of
	Lemma~\ref{lem:domination-columns} and consider the graphs $G_f$ as defined
	in~\eqref{eq:adjacency} with $X:=[q]$. Their common vertex set is $V:=X\times \mathbb F_2^D$ and
the common order is
	\begin{equation}\label{eq:domination-exponent}
		n_m:=q2^D=2^{km+\lceil c\log_2m\rceil}.
	\end{equation}
	All these graphs are $k$-WL-equivalent even with the fibres coloured
	individually, by Lemma~\ref{lem:wl}.
	
Let $K:=[k+1]$ index the planted columns.
Take any map $\sigma:X\to K$ fixing $K$
	pointwise. Define $g(x,y):=\mathbf1_{\{\sigma(x)\ne\sigma(y)\}}$ for $x,y\in X$.
	This function is symmetric with zero diagonal. Clearly,
	\begin{equation}\label{eq:domination-base-twist}
		\sum_{x\in K}g(x,y)=k, \quad\text{for every }y\in X,
	\end{equation}
	with the addition taken in $\mathbb F_2$.
	
Let us show that $R_0:=\{(x,0):x\in K\}$ dominates $G_g$. Indeed, an
	undominated vertex $(y,v)$ would lie outside $R_0$ and satisfy
	$v\cdot\phi(x)+g(x,y)=1$ for every $x\in K$, by~\eqref{eq:adjacency}.
	By summing over $K$ and using \eqref{eq:domination-circuit}
	and~\eqref{eq:domination-base-twist}, we get $k+1=k$ in
	$\mathbb F_2$, a contradiction.
	
Thus $\gamma(G_g)\le k+1$. We will show that there is a function $f:X\times X\to\mathbb F_2$ such that
$\gamma(G_f)>r$. In fact, we will require the stronger property that no $r$ vertices
of $G_f$ can dominate $V\setminus V_1$. This property will be used later to
 achieve every sufficiently large graph order (not only those of the form $n_m$), as we will pad
both $G_g$ and $G_f$ with new vertices, all connected to $V_1$.

Choose the entries $f(x,y)$, $1\le x<y\le q$,
independently and uniformly from $\mathbb F_2$, and extend $f$ by
	symmetry with zero diagonal. For a vertex set $R\subseteq V$, let $E_R$ be
	the event that $R$ dominates every $(y,0)$
	with $y\in X\setminus\{1\}$ in the graph $G_f$. Fix a non-empty $R$ of size at most $r$, and put
	$S:=\{x\in X:R\cap V_x\ne\emptyset\}$. In each $V_x$ with $x\in S$
	choose one vertex $(x,u_x)\in R$. Put $s:=|S|$,
	\[
	U:=\operatorname{span}\{u+u_x:(x,u)\in R\}\quad\text{and}\quad d:=\dim U.
	\]
	Since one generator in each occupied fibre is $u_x+u_x=0$, we have $d+s\le |R|$.
	Let $J$ be the set of $y\in X\setminus(S\cup\{1\})$ for which
	$\phi(y)\in U^\perp$. By~\eqref{eq:domination-richness},
	\begin{equation}\label{eq:domination-candidate-fibres}
		|J|\ge q2^{-d-3}-s-1\ge q2^{-d-4},
	\end{equation}
	where the last inequality holds since
	$q2^{-r-4}\ge m^c/16\ge r+1$, by~\eqref{eq:domination-scales}.
	
	For $y\in J$, all vertices $(x,u)\in R$ in the same fibre have
	$u\cdot\phi(y)=u_x\cdot\phi(y)$. As $y\notin S$,
	\eqref{eq:adjacency} shows that $(y,0)$ is undominated precisely when
	\[
	f(x,y)=1+u_x\cdot\phi(y), \quad\text{for every }x\in S.
	\]
	These equations prescribe $s$ independent bits, so the probability
	is $2^{-s}$. The events for distinct $y\in J$ depend on disjoint
	sets of bits, since $J\cap S=\emptyset$. As $1\notin J$, we conclude by
	\eqref{eq:domination-candidate-fibres} and $d+s\le r$ that
	\[
	\mathbb P(E_R)\le(1-2^{-s})^{|J|}
	\le\exp(-q2^{-d-s-4})\le\exp(-q2^{-r-4}).
	\]
	Since $E_\emptyset$ is impossible, the union bound over the at most
	$(r+1)n_m^r$ choices of $R$ gives
	\begin{equation}\label{eq:domination-no-small-set}
		\mathbb P\Bigl(\bigcup_{R\subseteq V,\ |R|\le r}E_R\Bigr)
		\le(r+1)\exp\bigl(r\ln n_m-q2^{-r-4}\bigr)=o(1).
	\end{equation}
	Indeed, $r\ln n_m=O_k(m^2)$ by~\eqref{eq:domination-exponent},
	whereas $q2^{-r-4}\ge m^c/16$. Fix a function $f$ for which every such
	$R$ leaves some vertex $(y,0)$ outside $V_1$ undominated.
	
	Given a sufficiently large $n$, take the largest $m$ with $n_m\le n$. Let $g$ and $f$ be as above.
	Adjoin a clique of order $n-n_m$ to each of $G_g$ and $G_f$, joining
	each new vertex to all of $V_1$ and to no other old vertex. Call the
	resulting graphs $G_n$ and $H_n$, respectively. The fibre-preserving
	strategy of Lemma~\ref{lem:wl} extends by a fixed bijection between
	the new cliques, since all new vertices have the same set $V_1$ of
	old neighbours. Hence $G_n\equiv_k H_n$.
	
	The set $R_0$ contains $(1,0)$, so it dominates all new vertices (in addition to dominating $V$). Thus 
	$\gamma(G_n)\le k+1$. Now take any
	set of at most $r$ vertices in $H_n$. Its old vertices leave some
	$(y,0)$ with $y\ne1$ undominated, and its new vertices have no
	neighbours in $V_y$. Thus $\gamma(H_n)>r$. Since $r\ge k$ for large
	$m$, Lemma~\ref{lm:dom} gives $\gamma(G_n)>k$, and hence
	$\gamma(G_n)=k+1$.
	
	Finally, $\lceil c\log_2(m+1)\rceil-\lceil c\log_2m\rceil$ is
	either zero or one for all large $m$. By~\eqref{eq:domination-exponent},
	$n_m\le n<n_{m+1}\le2^{k+1}n_m$, so $\log_2 n=km+O_k(\ln m)$.
	Since $\gamma(H_n)\ge r+1>m-c\log_2m$, it follows that
	\[
	\gamma(H_n)\ge\frac1k\log_2 n-O_k(\ln\ln n),
	\]
	which implies~\eqref{eq:domination-large}.
\end{proof}

\subsection{The optimal growth rate}\label{ss:growth}

For completeness we define, similarly to \cite{ArvindFuhlbruckKoblerVerbitsky22}, the \emph{$k$-WL invariance ratio} of the
domination number at order $n\ge1$ by
\begin{equation*}
 R_k^\gamma(n):=
 \max_{\substack{|V(G)|=|V(H)|=n\\G\equiv_k H}}
 \frac{\gamma(G)}{\gamma(H)}.
\end{equation*}
Let us show that for each fixed $k\ge1$,
\begin{equation}\label{eq:domination-ratio-order}
 R_k^\gamma(n)=\Theta_k(\ln n),\quad\text{as $n\rightarrow\infty$.}
\end{equation}
The lower bound in \eqref{eq:domination-ratio-order} follows from
Theorem~\ref{thm:domination} for $k\ge2$. (For $k=1$, use the same
pairs as for $k=2$.) It remains to prove the upper bound.

The \emph{Fractional Dominating Set Problem} is the linear program
\begin{eqnarray*}
\min \sum_{v\in V(G)} y_v&&\text{subject to} \\
y_v&\ge0,\quad &\text{for every }v\in V(G),\\
\sum_{v\in N[u]}y_v&\ge1,\quad&\text{for every }u\in V(G).
\end{eqnarray*}
 (Recall that $N[u]=N(u)\cup \{u\}$ denotes the closed neighbourhood of $u$.)
The value of this LP is the \emph{fractional domination number}~$\gamma_{\mathrm f}(G)$.
Rubalcaba~\cite[Corollary 2.5.4]{Rubalcaba05} proved that this
parameter is invariant under fractional isomorphism, equivalently
under $1$-WL equivalence; cf.~\cite[Section~4.2]{ArvindFuhlbruckKoblerVerbitsky22} and \cite[Theorem~4.5]{BonomoTilli20}.

A general bound by Lov{\'{a}}sz \cite{Lovasz75} on the integrality gap
of the fractional covering number for hypergraphs, applied to the family
of closed neighbourhoods $N[u]$ indexed by $u\in V(G)$, gives
$\gamma(G)\le(1+\ln(1+\Delta(G)))\,\gamma_{\mathrm f}(G)$, where $\Delta(G)$ is the maximum degree of $G$. It follows that
the integrality gap for the domination number is at most logarithmic.
More precisely,
\begin{equation}\label{eq:domination-rounding}
 \gamma_{\mathrm f}(G)\le\gamma(G)\le(1+\ln n)\gamma_{\mathrm f}(G).
\end{equation}
(Note that the upper bound in \refeq{domination-rounding} is optimal up to a 
constant factor because for a random graph $G=G(n,1/2)$, we have with high probability
$\gamma_{\mathrm f}(G)=2+o(1)$ and $\gamma(G)=(1+o(1))\log_2n$ due to \cite{ChappellGimbelHartman18}
and \cite{WielandG01} respectively.)
Since $k$-WL equivalence implies $1$-WL equivalence, we have
\begin{equation*}
 R_k^\gamma(n)\le1+\ln n, \quad\text{for every $k\ge1$},
\end{equation*}
completing the proof of~\eqref{eq:domination-ratio-order}.

\section{Concluding remarks}\label{sec:conclusion}

For fixed $0<\varepsilon<1/4$, Theorem~\ref{thm:logarithmic}
and~\cite[Theorem~5.9]{DahanGroheNeuenNovotny26} determine the
order of the WL dimension needed to distinguish graphs at edit
distance at least $\varepsilon n^2$. It would be interesting to
determine the optimal dependence on $\varepsilon$, especially as
$\varepsilon$ tends to zero or to $1/4$. More generally, the
largest normalised edit distance within a $\lfloor c\ln n\rfloor$-WL
class, for a fixed $c>0$, remains to be determined. Theorem~\ref{thm:sublog}
treats dimensions $k(n)$ for which $k(n)/\ln n\to0$.

The lower bounds concern the Weisfeiler--Leman hierarchy. The
question of a polynomial-time algorithm, for each fixed
$\varepsilon>0$, that distinguishes isomorphic graphs from pairs
at edit distance at least $\varepsilon n^2$ remains separate;
it is posed in~\cite[p.~18]{DahanGroheNeuenNovotny26}.

\section*{Acknowledgements}

Oleg Pikhurko was supported by ERC Advanced Grant 101020255 and
by a grant of access to OpenAI models through the ChatGPT for
Academic Researchers program.
Oleg Verbitsky was funded by the Deutsche Forschungsgemeinschaft (DFG, German Research Foundation) -- project number 572124308.

\section*{AI Disclosure}

All key proof ideas in this paper were found with the help of ChatGPT 6.2 Astra. Generative AI was also used to assist in simplifying the proofs and writing the paper.
The authors
take full responsibility for the content of this paper.

\bibliographystyle{abbrv}
\bibliography{bibexport}

\end{document}